\documentclass[12pt,leqno]{amsart}
\usepackage{amssymb}
\usepackage{xypic}
\begin{document}
\theoremstyle{plain}
\newtheorem{thm}{Theorem}[section]
\newtheorem*{thm1}{Theorem 1}
\newtheorem*{thm2}{Theorem 2}
\newtheorem{lemma}[thm]{Lemma}
\newtheorem{lem}[thm]{Lemma}
\newtheorem{cor}[thm]{Corollary}
\newtheorem{prop}[thm]{Proposition}
\newtheorem{propose}[thm]{Proposition}
\newtheorem{variant}[thm]{Variant}
\theoremstyle{definition}
\newtheorem{notations}[thm]{Notations}
\newtheorem{rem}[thm]{Remark}
\newtheorem{rmk}[thm]{Remark}
\newtheorem{rmks}[thm]{Remarks}
\newtheorem{defn}[thm]{Definition}
\newtheorem{ex}[thm]{Example}
\newtheorem{claim}[thm]{Claim}
\newtheorem{ass}[thm]{Assumption}
\numberwithin{equation}{section}
\newcounter{elno}                
\def\points{\list
{\hss\llap{\upshape{(\roman{elno})}}}{\usecounter{elno}}} 
\let\endpoints=\endlist


\catcode`\@=11
%
%
\def\opn#1#2{\def#1{\mathop{\kern0pt\fam0#2}\nolimits}} 
\def\bold#1{{\bf #1}}%
\def\underrightarrow{\mathpalette\underrightarrow@}
\def\underrightarrow@#1#2{\vtop{\ialign{$##$\cr
 \hfil#1#2\hfil\cr\noalign{\nointerlineskip}%
 #1{-}\mkern-6mu\cleaders\hbox{$#1\mkern-2mu{-}\mkern-2mu$}\hfill
 \mkern-6mu{\to}\cr}}}
\let\underarrow\underrightarrow
\def\underleftarrow{\mathpalette\underleftarrow@}
\def\underleftarrow@#1#2{\vtop{\ialign{$##$\cr
 \hfil#1#2\hfil\cr\noalign{\nointerlineskip}#1{\leftarrow}\mkern-6mu
 \cleaders\hbox{$#1\mkern-2mu{-}\mkern-2mu$}\hfill
 \mkern-6mu{-}\cr}}}
%
%

%
\def\:{\colon}
\let\oldtilde=\tilde
\def\tilde#1{\mathchoice{\widetilde{#1}}{\widetilde{#1}}%
{\indextil{#1}}{\oldtilde{#1}}}
\def\indextil#1{\lower2pt\hbox{$\textstyle{\oldtilde{\raise2pt%
\hbox{$\scriptstyle{#1}$}}}$}}
\def\pnt{{\raise1.1pt\hbox{$\textstyle.$}}}
%

%
\let\amp@rs@nd@\relax
\newdimen\ex@\ex@.2326ex
\newdimen\bigaw@l
\newdimen\minaw@
\minaw@16.08739\ex@
\newdimen\minCDaw@
\minCDaw@2.5pc
\newif\ifCD@
\def\minCDarrowwidth#1{\minCDaw@#1}
\newenvironment{CD}{\@CD}{\@endCD}
\def\@CD{\def\A##1A##2A{\llap{$\vcenter{\hbox
 {$\scriptstyle##1$}}$}\Big\uparrow\rlap{$\vcenter{\hbox{%
$\scriptstyle##2$}}$}&&}%
\def\V##1V##2V{\llap{$\vcenter{\hbox
 {$\scriptstyle##1$}}$}\Big\downarrow\rlap{$\vcenter{\hbox{%
$\scriptstyle##2$}}$}&&}%
\def\={&\hskip.5em\mathrel
 {\vbox{\hrule width\minCDaw@\vskip3\ex@\hrule width
 \minCDaw@}}\hskip.5em&}%
\def\verteq{\Big\Vert&&}%
\def\noarr{&&}%
\def\vspace##1{\noalign{\vskip##1\relax}}\relax\let\amp@rs@nd@&\iffalse}\fi
 \CD@true\vcenter\bgroup\relax\let\\=\cr\iffalse}\fi\tabskip\z@skip\baselineskip20\ex@
 \lineskip3\ex@\lineskiplimit3\ex@\halign\bgroup
 &\hfill$\m@th##$\hfill\cr}
\def\@endCD{\cr\egroup\egroup}
%
\def\>#1>#2>{\amp@rs@nd@\setbox\z@\hbox{$\scriptstyle
 \;{#1}\;\;$}\setbox\@ne\hbox{$\scriptstyle\;{#2}\;\;$}\setbox\tw@
 \hbox{$#2$}\ifCD@
 \global\bigaw@\minCDaw@\else\global\bigaw@\minaw@\fi
 \ifdim\wd\z@>\bigaw@\global\bigaw@\wd\z@\fi
 \ifdim\wd\@ne>\bigaw@\global\bigaw@\wd\@ne\fi
 \ifCD@\hskip.5em\fi
 \ifdim\wd\tw@>\z@
 \mathrel{\mathop{\hbox to\bigaw@{\rightarrowfill}}\limits^{#1}_{#2}}\else
 \mathrel{\mathop{\hbox to\bigaw@{\rightarrowfill}}\limits^{#1}}\fi
 \ifCD@\hskip.5em\fi\amp@rs@nd@}
\def\<#1<#2<{\amp@rs@nd@\setbox\z@\hbox{$\scriptstyle
 \;\;{#1}\;$}\setbox\@ne\hbox{$\scriptstyle\;\;{#2}\;$}\setbox\tw@
 \hbox{$#2$}\ifCD@
 \global\bigaw@\minCDaw@\else\global\bigaw@\minaw@\fi
 \ifdim\wd\z@>\bigaw@\global\bigaw@\wd\z@\fi
 \ifdim\wd\@ne>\bigaw@\global\bigaw@\wd\@ne\fi
 \ifCD@\hskip.5em\fi
 \ifdim\wd\tw@>\z@
 \mathrel{\mathop{\hbox to\bigaw@{\leftarrowfill}}\limits^{#1}_{#2}}\else
 \mathrel{\mathop{\hbox to\bigaw@{\leftarrowfill}}\limits^{#1}}\fi
 \ifCD@\hskip.5em\fi\amp@rs@nd@}
%
%
\newenvironment{CDS}{\@CDS}{\@endCDS}
\def\@CDS{\def\A##1A##2A{\llap{$\vcenter{\hbox
 {$\scriptstyle##1$}}$}\Big\uparrow\rlap{$\vcenter{\hbox{%
$\scriptstyle##2$}}$}&}%
\def\V##1V##2V{\llap{$\vcenter{\hbox
 {$\scriptstyle##1$}}$}\Big\downarrow\rlap{$\vcenter{\hbox{%
$\scriptstyle##2$}}$}&}%
\def\={&\hskip.5em\mathrel
 {\vbox{\hrule width\minCDaw@\vskip3\ex@\hrule width
 \minCDaw@}}\hskip.5em&}
\def\verteq{\Big\Vert&}
\def\novarr{&}
\def\noharr{&&}
\def\SE##1E##2E{\slantedarrow(0,18)(4,-3){##1}{##2}&}
\def\SW##1W##2W{\slantedarrow(24,18)(-4,-3){##1}{##2}&}
\def\NE##1E##2E{\slantedarrow(0,0)(4,3){##1}{##2}&}
\def\NW##1W##2W{\slantedarrow(24,0)(-4,3){##1}{##2}&}
\def\slantedarrow(##1)(##2)##3##4{%
\thinlines\unitlength1pt\lower 6.5pt\hbox{\begin{picture}(24,18)%
\put(##1){\vector(##2){24}}%
\put(0,8){$\scriptstyle##3$}%
\put(20,8){$\scriptstyle##4$}%
\end{picture}}}
\def\vspace##1{\noalign{\vskip##1\relax}}\relax\let\amp@rs@nd@&\iffalse}\fi
 \CD@true\vcenter\bgroup\relax\let\\=\cr\iffalse}\fi\tabskip\z@skip\baselineskip20\ex@
 \lineskip3\ex@\lineskiplimit3\ex@\halign\bgroup
 &\hfill$\m@th##$\hfill\cr}
\def\@endCDS{\cr\egroup\egroup}
%
\newdimen\TriCDarrw@
\newif\ifTriV@
\newenvironment{TriCDV}{\@TriCDV}{\@endTriCD}
\newenvironment{TriCDA}{\@TriCDA}{\@endTriCD}
\def\@TriCDV{\TriV@true\def\TriCDpos@{6}\@TriCD}
\def\@TriCDA{\TriV@false\def\TriCDpos@{10}\@TriCD}
\def\@TriCD#1#2#3#4#5#6{%
\setbox0\hbox{$\ifTriV@#6\else#1\fi$}
\TriCDarrw@=\wd0 \advance\TriCDarrw@ 24pt
\advance\TriCDarrw@ -1em
\def\SE##1E##2E{\slantedarrow(0,18)(2,-3){##1}{##2}&}
\def\SW##1W##2W{\slantedarrow(12,18)(-2,-3){##1}{##2}&}
\def\NE##1E##2E{\slantedarrow(0,0)(2,3){##1}{##2}&}
\def\NW##1W##2W{\slantedarrow(12,0)(-2,3){##1}{##2}&}
\def\slantedarrow(##1)(##2)##3##4{\thinlines\unitlength1pt
\lower 6.5pt\hbox{\begin{picture}(12,18)%
\put(##1){\vector(##2){12}}%
\put(-4,\TriCDpos@){$\scriptstyle##3$}%
\put(12,\TriCDpos@){$\scriptstyle##4$}%
\end{picture}}}
\def\={\mathrel {\vbox{\hrule
   width\TriCDarrw@\vskip3\ex@\hrule width
   \TriCDarrw@}}}
\def\>##1>>{\setbox\z@\hbox{$\scriptstyle
 \;{##1}\;\;$}\global\bigaw@\TriCDarrw@
 \ifdim\wd\z@>\bigaw@\global\bigaw@\wd\z@\fi
 \hskip.5em
 \mathrel{\mathop{\hbox to \TriCDarrw@
{\rightarrowfill}}\limits^{##1}}
 \hskip.5em}
\def\<##1<<{\setbox\z@\hbox{$\scriptstyle
 \;{##1}\;\;$}\global\bigaw@\TriCDarrw@
 \ifdim\wd\z@>\bigaw@\global\bigaw@\wd\z@\fi
 \mathrel{\mathop{\hbox to\bigaw@{\leftarrowfill}}\limits^{##1}}
 }
 \CD@true\vcenter\bgroup\relax\let\\=\cr\iffalse}\fi
 \tabskip\z@skip\baselineskip20\ex@
 \lineskip3\ex@\lineskiplimit3\ex@
 \ifTriV@
 \halign\bgroup
 &\hfill$\m@th##$\hfill\cr
#1&\multispan3\hfill$#2$\hfill&#3\\
&#4&#5\\
&&#6\cr\egroup%
\else
 \halign\bgroup
 &\hfill$\m@th##$\hfill\cr
&&#1\\%
&#2&#3\\
#4&\multispan3\hfill$#5$\hfill&#6\cr\egroup
\fi}
\def\@endTriCD{\egroup} 
\newcommand{\mc}{\mathcal} 
\newcommand{\mb}{\mathbb} 
\newcommand{\surj}{\twoheadrightarrow} 
\newcommand{\inj}{\hookrightarrow} \newcommand{\zar}{{\rm zar}} 
\newcommand{\an}{{\rm an}} \newcommand{\red}{{\rm red}} 
\newcommand{\Rank}{{\rm rk}} \newcommand{\codim}{{\rm codim}} 
\newcommand{\rank}{{\rm rank}} \newcommand{\Ker}{{\rm Ker \ }} 
\newcommand{\Pic}{{\rm Pic}} \newcommand{\Div}{{\rm Div}} 
\newcommand{\Hom}{{\rm Hom}} \newcommand{\im}{{\rm im}} 
\newcommand{\Spec}{{\rm Spec \,}} \newcommand{\Sing}{{\rm Sing}} 
\newcommand{\sing}{{\rm sing}} \newcommand{\reg}{{\rm reg}} 
\newcommand{\Char}{{\rm char}} \newcommand{\Tr}{{\rm Tr}} 
\newcommand{\Gal}{{\rm Gal}} \newcommand{\Min}{{\rm Min \ }} 
\newcommand{\Max}{{\rm Max \ }} \newcommand{\Alb}{{\rm Alb}\,} 
\newcommand{\GL}{{\rm GL}\,} 
\newcommand{\ie}{{\it i.e.\/},\ } \newcommand{\niso}{\not\cong} 
\newcommand{\nin}{\not\in} 
\newcommand{\soplus}[1]{\stackrel{#1}{\oplus}} 
\newcommand{\by}[1]{\stackrel{#1}{\rightarrow}} 
\newcommand{\longby}[1]{\stackrel{#1}{\longrightarrow}} 
\newcommand{\vlongby}[1]{\stackrel{#1}{\mbox{\large{$\longrightarrow$}}}} 
\newcommand{\ldownarrow}{\mbox{\Large{\Large{$\downarrow$}}}} 
\newcommand{\lsearrow}{\mbox{\Large{$\searrow$}}} 
\renewcommand{\d}{\stackrel{\mbox{\scriptsize{$\bullet$}}}{}} 
\newcommand{\dlog}{{\rm dlog}\,} 
\newcommand{\longto}{\longrightarrow} 
\newcommand{\vlongto}{\mbox{{\Large{$\longto$}}}} 
\newcommand{\limdir}[1]{{\displaystyle{\mathop{\rm lim}_{\buildrel\longrightarrow\over{#1}}}}\,} 
\newcommand{\liminv}[1]{{\displaystyle{\mathop{\rm lim}_{\buildrel\longleftarrow\over{#1}}}}\,} 
\newcommand{\norm}[1]{\mbox{$\parallel{#1}\parallel$}} 
\newcommand{\boxtensor}{{\Box\kern-9.03pt\raise1.42pt\hbox{$\times$}}} 
\newcommand{\into}{\hookrightarrow} \newcommand{\image}{{\rm image}\,} 
\newcommand{\Lie}{{\rm Lie}\,} 
\newcommand{\CM}{\rm CM}
\newcommand{\sext}{\mbox{${\mathcal E}xt\,$}} 
\newcommand{\shom}{\mbox{${\mathcal H}om\,$}} 
\newcommand{\coker}{{\rm coker}\,} 
\newcommand{\sm}{{\rm sm}} 
\newcommand{\tensor}{\otimes} 
\renewcommand{\iff}{\mbox{ $\Longleftrightarrow$ }} 
\newcommand{\supp}{{\rm supp}\,} 
\newcommand{\ext}[1]{\stackrel{#1}{\wedge}} 
\newcommand{\onto}{\mbox{$\,\>>>\hspace{-.5cm}\to\hspace{.15cm}$}} 
\newcommand{\propsubset} {\mbox{$\textstyle{ 
\subseteq_{\kern-5pt\raise-1pt\hbox{\mbox{\tiny{$/$}}}}}$}} 
\newcommand{\sB}{{\mathcal B}} \newcommand{\sC}{{\mathcal C}} 
\newcommand{\sD}{{\mathcal D}} \newcommand{\sE}{{\mathcal E}} 
\newcommand{\sF}{{\mathcal F}} \newcommand{\sG}{{\mathcal G}} 
\newcommand{\sH}{{\mathcal H}} \newcommand{\sI}{{\mathcal I}} 
\newcommand{\sJ}{{\mathcal J}} \newcommand{\sK}{{\mathcal K}} 
\newcommand{\sL}{{\mathcal L}} \newcommand{\sM}{{\mathcal M}} 
\newcommand{\sN}{{\mathcal N}} \newcommand{\sO}{{\mathcal O}} 
\newcommand{\sP}{{\mathcal P}} \newcommand{\sQ}{{\mathcal Q}} 
\newcommand{\sR}{{\mathcal R}} \newcommand{\sS}{{\mathcal S}} 
\newcommand{\sT}{{\mathcal T}} \newcommand{\sU}{{\mathcal U}} 
\newcommand{\sV}{{\mathcal V}} \newcommand{\sW}{{\mathcal W}} 
\newcommand{\sX}{{\mathcal X}} \newcommand{\sY}{{\mathcal Y}} 
\newcommand{\sZ}{{\mathcal Z}} \newcommand{\ccL}{\sL} 
 \newcommand{\A}{{\mathbb A}} \newcommand{\B}{{\mathbb 
B}} \newcommand{\C}{{\mathbb C}} \newcommand{\D}{{\mathbb D}} 
\newcommand{\E}{{\mathbb E}} \newcommand{\F}{{\mathbb F}} 
\newcommand{\G}{{\mathbb G}} \newcommand{\HH}{{\mathbb H}} 
\newcommand{\I}{{\mathbb I}} \newcommand{\J}{{\mathbb J}} 
\newcommand{\M}{{\mathbb M}} \newcommand{\N}{{\mathbb N}} 
\renewcommand{\P}{{\mathbb P}} \newcommand{\Q}{{\mathbb Q}} 

\newcommand{\R}{{\mathbb R}} \newcommand{\T}{{\mathbb T}} 
\newcommand{\U}{{\mathbb U}} \newcommand{\V}{{\mathbb V}} 
\newcommand{\W}{{\mathbb W}} \newcommand{\X}{{\mathbb X}} 
\newcommand{\Y}{{\mathbb Y}} \newcommand{\Z}{{\mathbb Z}} 

\title{HK density function and nonmembers of the tight closure }

\author{V. Trivedi and K.I. Watanabe}
\address{Department of Mathematics, University at Buffalo (SUNY), Buffalo, NY 14260, USA}
\email{vijaylax@buffalo.edu; watnbkei@gmail.com}
\date{}
\maketitle

\begin{abstract}Let $R$ be a standard graded domain of dimension 
$d\geq 2$ and  multiplicity $e(R)$. Let  $I\subset R $ be a graded ideal of finite colength and  $z\in R$   a 
homogeneous element. It is  known that 
the HK density functions $f_{R, I}$ and $f_{R, I+zR}$ are the same if and only if $z\in I^{\ast}$, the tight closure of $I$. It is natural  to seek the quantitative information about the difference 
 $f_{R, I} - f_{R, I+zR}$, when $z\not\in I^{\ast}$.

Here we show that 
there is an explicit $\epsilon >0$, depending on $z$ and $I$, such that 
\begin{enumerate}
\item $f_{R, I}(x) > f_{R, I+zR}(x)$ for all $x\in (m_0, m_0+\epsilon)$, where   $m_0 = \deg~z$. 
\item $f_{R, I}(x) =  f_{R, I+zR}(x)$ for all $x\leq  m_0$, and
as a consequence  
\item we have $\oplus_{m\geq c^I({\bf m})} {\bf m}_m \subseteq I^{\ast}$,  where ${\bf m}$ is the graded maximal ideal.
\end{enumerate}

More generally if $I$ is graded but not necessarily of finite colength then 
for all $x\in (m_0, m_0+\epsilon)$
$$\liminf_{q\to \infty}\frac{\ell\left(({(I+zR)^{[q]}}/{I^{[q]}})_{\lfloor xq\rfloor}\right)}{q^{d-1}} 
\geq   
\frac{e(R)}{(d-1)!}(x-m_0)^{d-1}.$$

Therefore for two graded ideals  $ I\subset J$  in $R$ such that $\ell(J^{\ast}/I^{\ast})<\infty$
we have 
 $$\oplus_{m\geq m_{I,J}}J_m\subseteq I^{\ast},
  $$  
where
$$m_{I,J}=  \sup\{x\geq 0\mid \liminf_{q\to \infty}
\frac{\ell(J^{[q]}/I^{[q]})_{\lfloor xq\rfloor }}{q^{d-1}} \neq 0\}.$$

 We also compute a set of explicit examples to study 
the behaviour of 
 difference function $f_{R, I}-f_{R, I+zR}$.
 \end{abstract}

\section{Introduction}

Consider a standard graded 
ring $R$ of dimension $d\geq 2$ over a perfect field of characteristic $p>0$. 
It is an established fact ([T1]) that if $I\subseteq J$ are two graded ideals of finite colengths in $R$ then
their tight closures satisfy  $I^{\ast} = J^{\ast}$  if and only if they have the same  HK density functions; recall that  for a pair $(R, I)$ the HK density function is given by 

 $$f_{R, I}(x) = \lim_{q\to \infty}\frac{\ell_R(R/I^{[q]})_{\lfloor xq\rfloor}}{q^{d-1}},~~~~
\mbox{where}~~~~ q=p^n.$$
In this paper we study the behaviour of $f_{R, I}-f_{R, J}$ when $I$ and $J$  do not have the same tight closure.

The HK density function was introduced to   study the  positive characteristic invariant, the  Hilbert-Kunz multiplicity $e_{HK}(R, I)$,
which was introduced by Monsky [Mo], for a Noetherian local ring of positive characteristic and an ideal $I$ of finite colength as follows. Monsky's definition is as follows.

$$e_{HK}(R, I) =  \lim_{q\to \infty}\frac{\ell(R/I^{[q]})}{q^d}.$$

\vspace{10pt}

We will use the following properties of the HK density functions, (see survey [T3] for details). 

\vspace{5pt}

\noindent{\bf Properties}
\begin{enumerate}
\item (Associativity) The associativity formula holds for the HK density function, which allows us to assume $R$ is a domain.

\item  (Tight closure) If $R$ is an equidimensional ring and $(R, I)$ and $(R, J)$ 
two graded pairs with   $I \subseteq J$ then
$$f_{R, I} \equiv f_{R, J}~~\mbox{if and only if}~~ J\subseteq I^{\ast},$$
where
$I^{\ast}$ denotes the {\em tight closure} of $I$ in $R$.
\item  {(Multiplicative property)}: 
If  $(R, I)$ and $(S, J)$ are two graded pairs and
$H_{R}(x) = e(R)x^{d-1}{(d-1)!}$, where
$e(R)$ denotes the  multiplicity of $R$ with
respect to its irrelevant maximal ideal ${\bf m}$ and $d = \dim~R$,
 then, for all $x\in \R_{\geq 0}$, the Segre product $(R\#S, I\#J)$
satisfies
$$ H_{R\#S}(x)-f_{R\#S, I\# J}(x)  =
\big(H_{R}(x) - f_{R, I}(x)\big)
\big(H_{S}(x) - f_{S,J}(x)\big).$$

\item (Theorem~1.1 in  [T1]) The function $f_{R,I}$ is a compactly supported continuous function such that  
$$\int_{\R}f_{R, I}(x)dx = e_{HK}(R, I).$$

\item ([TW1]) Let the {\em $F$-threshold}, $c^I({\bf m})$, of ${\bf m}$ with respect to $I$ (following  [MTW] and [DsNbP]) is 
 given by
$$c^{I}({\bf m}) =  \lim_{q\to \infty}
\frac{\mbox{min}~\{r\mid {\bf m}^{r+1}\subseteq {I}^{[q]}\}}{q},$$
then  
$\alpha(R, I) = \sup\{x\mid f_{R, I}(x)>0\} \leq c^I({\bf m})$ 
and the equality 
$\alpha(R, I) = c^I({\bf m})$
holds in the following cases:
\begin{enumerate}\item 
When the  normalization $S$ of $R$ is 
 strongly $F$-regular on its punctured spectrum.
 In particular whenever $\dim~R =2$
 
\item When $I$ is generated by  homogeneous system of parameters. In this case, if the generators  of a s.o.p. are of degrees $m_1, m_2, \ldots, m_d$ then  
$$\alpha(R,I) = c^I({\bf m}) = m_1+m_2+\cdots+m_d.$$

 \end{enumerate}
 \end{enumerate}

We recall that  for an ideal $I$, 
 the membership of an element in the tight closure $I^{\ast}$ is determined by the  test elements of the ring. Here using test elements we analyse the behaviour of the HK density function $f_{R, I+zR}$ when $z\not\in I^{\ast}$. 
First we recall some relevant definitions.

\begin{defn} Let $S$ be a Noetherian ring of characteristic $p>0$. Let $I$ be an ideal of $S$.
 Here  $S^0$ denotes the complement of the union 
 of   minimal primes of $S$. 
 
 An element $z\in S$ is in the {\em tight closure} $I^{\ast}$ of $I$ if there is $c_1 \in S^0$
 such that $c_1z^q \in I^{[q]}$, for 
 all $q = p^e\gg 0$.
 
 An element $c_1\in S^0$ is a test element of $S$ if for every ideal $I\subset S$ and every $x\in I^{\ast}$ we have $c_1x^q \in I^{[q]}$ for all $q\geq 1$.
 \end{defn}

In [HH] the existence of the test elements was established   when $R$ is torsion free, generically smooth  and an integral extension over a regular domain.

Using test elements, we first show that if $I$ is a graded ideal not necessarily of finite colength in $R$, and $z\not\in I^{\ast}$ a homogeneous element then  for $J=I+zR$ there exists an explicit  lower bound on the asymptotic growth of $J^{[q]}/I^{[q]}$ around $m_0= \deg\;z$. More precisely we prove the following in Section~3.

\vspace{10pt}

\begin{lemma}\label{l3} Let $R = \oplus_{m\in \N}R_m$ be a standard graded domain as above with Hilbert-Samuel multiplicity $e(R)$ at the maximal ideal ${\bf m}$. Let $I$ be a graded 
ideal  in $R$ and let 
 $J = I+zR$, where $z\in R$ is  
a homogeneous element of degree $m_0$.
\begin{enumerate}\item If $z\in I^{\ast}$ then 
$\lim_{q\to \infty}\frac{1}{q^{d-1}}\ell\left(({J^{[q]}}/{I^{[q]}})_{\lfloor xq\rfloor}\right) = 0\quad \mbox{for all}\quad 
x\in \R$.
\item 
If $z\not\in  I^{\ast}$ then 
there is $\epsilon >0$ such that for all $x\in (m_0, m_0+\epsilon)$.
$$\liminf_{q\to \infty}\frac{1}{q^{d-1}}\ell\left(({J^{[q]}}/{I^{[q]}})_{\lfloor xq\rfloor}\right) 
\geq   
\frac{e(R)}{(d-1)!}(x-m_0)^{d-1}.$$

Moreover if $q_0$ is a power if $p$ such that $cz^{q_0}\not\in I^{[q_0]}$ then 
we can choose $$\epsilon = 1/q_0n(n!),$$ where $c$ and $n$ are as in Notation~\ref{n1}.
\end{enumerate}\end{lemma}

In particular  for two graded ideals $ I\subset J$  in $R$ with $\ell(J^{\ast}/I^{\ast})< \infty$ if we define 
  $$m_{I,J}=  \sup\{x\geq 0\mid \liminf_{q\to \infty}
\frac{\ell(J^{[q]}/I^{[q]})_{\lfloor xq\rfloor }}{q^{d-1}} \neq 0\}\quad\mbox{then}\quad 
 \oplus_{m\geq m_{I,J}}J_m\subseteq I^{\ast}.$$

\vspace{5pt}
Applying this result for graded ideals $I\subset J$ of finite colength we observe that the first point of separation of the two density functions is  the least degree of the homogeneous elements in 
$J\setminus I^{\ast}$, and therefore  is an 
integer.
On the other hand   Example~\ref{nondiscrete} shows that the point where the two 
functions meet again need not be an integer.

\begin{thm}\label{t1}Let $R$ be  a standard  domain over a perfect field. Let $I$ be a homogeneous ideal of finite colength.  Let $z$ be a homogeneous element such that $z\not\in I^{\ast}_{m_0}$ then
there is $\epsilon >0$ such that 
\begin{enumerate}
\item $f_{R, I}(x) > f_{R, I+zR}(x)$ for all $x\in (m_0, m_0+\epsilon)$
and
\item $f_{R, I}(x) =  f_{R, I+zR}(x)$ for all $x\leq  m_0$.
\end{enumerate}
Equivalently, if $J$ is a homogeneous ideal containing $I$ and  $n_1, n_2\in \N$
then 
$$f_{R, I}(x) = f_{R, J}(x) \quad\mbox{for all}\quad x\leq n_1 \iff
J_m \subseteq (I^*)_m\quad\mbox{for all}~~~ m\leq n_1.$$

 \end{thm}
 
 Using this one recover the following proposition~3.1 from [S] (see Corollary~\ref{cor1} which asserts that if $\nu(I)$ is the sum of degrees of any given  homogeneous system of parameter in $I$ then  
  $$\oplus_{m\geq \nu(I)}{\bf m}_m\subseteq I^{\ast}.$$
  
We construct a family of ideals to show that  number $ \nu(I)$ can be arbitrarily larger than $m_{I, {\bf m}}$  (see Remark~\ref{3.8}).

 Further  we show that for two ideals  $I\subseteq J$  both generated by homogeneous system of parameters if the last supporting points of the functions $f_{R, I}$ and $f_{R, J}$ (which in this case are  $c^I({\bf m})$ and $c^{J}({\bf m})$ 
  respectively) coincide then $I$ and $J$ are the same ideal.
 We give an example to show that this does not hold if one of the ideal is  not generated by a system of parameters.

\section{Preliminaries}
Throughout this paper we assume that 
 $R$ is a standard graded  domain 
of dimension $d\geq 2$ over a perfect field $R_0$ of characteristic $p>0$.

First two assertions of the following Lemma are well known (see Corollary~16.18 in [E]). The assertion (3) follows from Discussion~6.3 in [HH].

\begin{lemma}\label{lemma1} If $R$ is a standard graded domain of dimension $d$ over  an infinite field $k$ such that the quotient field $K(R)$  of $R$ is finitely generated and separable field extension over $k$. Then there exists a set of degree $1$ elements $\{x_1, \ldots, x_d\}$ in $R$
such  for $A = k[x_1, \ldots x_d]$ following holds.
 \begin{enumerate}
  \item $A\longto R$ is a finite  map of integral domains, In particular $A$ is $d$-dimensional polynomial ring
  and $L\tensor_AR = K(R)$ is the quotient field of $R$, where $L$ denotes the quotient field $k(x_1, \ldots, x_d)$ of $A$.
\item  $L\tensor_AR$ is a finite separable extension over 
 the field $L$.
\item There is a nonzero homogeneous element $a$ in $A$ 
such that the canonical $A$-algebra map $A^{1/q}\tensor_AR \longto R^{1/q}$ is a isomorphism after localization at $a$, which means
$(A_a)^{1/q}\tensor_{A_a}R_a \longto  (R_a)^{1/q}$ is an isomorphism, for all $q=p^n$, where for a domain $S$ the ring  $S^{1/q}$ denotes the ring obtained by adjoining $q^{th}$ 
root of elements of $S$. 
\end{enumerate}
\end{lemma}

First we prove in Proposition~\ref{p1}
the existence of homogeneous test element with certain properties.  The argument for this is an extraction of the argument  given in [HH]
(which was proved in general set up and hence more technical) and is formulated in the graded set up. 
 For the sake of self containment we also give below  a sketch of the simple argument of Lemma~6.4 of [HH].

\begin{lemma}\label{l1}Let 
 $ R^{\infty} = \cup_{p^e} R^{1/p^e}$ and let $A^{\infty} = \cup_{p^e}A^{1/p^e}$.
 There is a power $c$ of the homogeneous element $a\in A$ as above, such that 
 \begin{equation}\label{*}
 cR^{\infty} \subseteq 
 A^{\infty}[R] = 
 A^{\infty}\tensor_AR.
\end{equation}
 \end{lemma}
 \begin{proof} The natural map
 $A^{1/q}\tensor_AR\longto A^{1/q}[R]$
 is an isomorphism as
 both the sides are torsion free over $A$.
  Now by the direct limit argument  $A^{\infty}\tensor_AR$ can be identified with $A^{\infty}[R]\subseteq R^{\infty}$.

 Since   $R^{1/p}$ is finitely generated 
 as  $A^{1/p}[R]$-module and is isomorphic to $A^{1/p}[R]$ after inverting  a nonzero  element $a\in A$,
 there exists a 
 power of $a$, say $b$, such that $bR^{1/p}\subseteq A^{1/p}[R]$.
An induction argument on $e\geq 1$ gives 
$$b^hR^{1/p^e}\subseteq A^{1/p^e}\tensor R, \quad\mbox{where}\quad 
h=1+1/p+\cdots +1/p^{e-1}.$$
Therefore if $c=b^2$
 then
 $$cR^{1/q} \subseteq A^{1/q}[R] = A^{1/q}\tensor_AR\quad\mbox{for all}\quad q=p^e$$ 
 which  implies the assertion of the lemma.
\end{proof}

\begin{notations}\label{n1}Let $R$ be a standard graded domain of dimension $d\geq 2$ defined over an algebraically closed field $k$ of characteristic $p>0$. Let ${\bf m}$ denote the graded maximal ideal of $R$.
Following  Lemma~\ref{lemma1}
\begin{enumerate}
\item let 
  $A = k[x_1, \ldots, x_d]$ denote a polynomial ring such that the map
$A\longto R$ is a degree preserving integral extension of  graded rings. 
\item Let $n$ denote the rank of $R$ as an $A$-module.
 \item 
Let  $L = k(x_1, \ldots, x_d)$ denote the quotient field of $A$. Hence 
$L\tensor_A R$ is a finite separable field extension over $L$.
\item 
Let  $a\in A\setminus\{0\}$ be a homogeneous element 
such that 
 $A_a^{1/q}\tensor_{A_a}R_a \simeq A_a^{1/q}[R_a] =  
 (R_a)^{1/q}$ for all $q=p^n$
\item Let $c$ denote a homogeneous element which is a power of $a$ satisfying the property as in Lemma~\ref{l1}.
\item Let ${\tilde L}$ be the Galois closure of the field extension $K(R)/L$. Let $d$ be the order of the Galois group of ${\tilde L}/L$.
 \item 
Let $N:K(R)\longto L$ denote   the norm map,  given by
$N(w) = \prod_i \sigma_i(w)$ and 
where
$\sigma_1, \ldots, \sigma_n$  denote the $n$-distinct $L$ invariant embeddings 
of $K(R)$ in ${\tilde L}$.
 \end{enumerate}
 \end{notations}

\begin{rmk} The multiplicative property of the norm function
implies that the map $N:R\longto A$ extends  to  a well defined   map to $N:R^{\infty}
\longto A^{\infty}$, where for $u\in R^{\infty}$ we choose  $q\gg 0$ such that 
$u^q\in R$ then  
$u\longto N(u) = N(u^q)^{1/q}$.

Similarly  
an order  function $A\longto \Z_{\geq 0}\cup\{\infty\}$, where for $x\neq 0$ and
the graded maximal ideal ${\bf n}$ of $A$ we define 
$\mbox{order}(x) = \min\{h\mid x\in {\bf n}^h\}$,
can be extended 
to an order function 
 $A^{\infty}\longto \Q_{\geq 0}\cup \{\infty\}$ in the canonical way, {\em i.e.}, if  $u\in A^{\infty}$ then we define $\deg~u = \deg(u^q)/q$, where we choose a  $q>0$ such that $u^q\in A$.

 Note that for $x=0$ we define $\mbox{order}(x) = \infty$.
If $u$ is a homogeneous element of $A$ then $\mbox{order}(u) = \deg(u)$.
Further, for $u = \sum_{ij}\lambda_i\beta_j$, where $\lambda_i, \beta_j$ are nonzero elements of $A$, we have
 $\mbox{order}(u) = \min\{\mbox{order}(\lambda_i)+\mbox{order}{\beta_j}\}_{i,j}$.
\end{rmk}

The following lemma follows from  Lemma~6.10 in [HH], by taking grading as the valuation on $R$.

\begin{lemma}\label{l2.5}Let ${\bf m}$ and ${\bf n}$ denote the graded maximal ideals of $R$ and $A$ respectively. 
Then 
$$u\in {\bf m}A^{\infty}[R]\cap A^{\infty}\implies
u^d\in {\bf n}A^{\infty},\quad{where}\quad d = |\mbox{Gal}({\tilde L}/L)|.$$

In particular 
 $\mbox{order}(u) \geq 1/d\geq 1/n!$. 
 \end{lemma}
 \begin{proof}Let $G$ be the Galois group of the extension ${\tilde L}/L$ generated by $g_1, \ldots, g_d$.
Let $R_{\tilde L}$   be the integral closure of $R$ in ${\tilde L}$. Then 
   $R_{\tilde L}$ is a normal domain which is finite $A$-module.
  Let $x_1, \ldots, x_h$ denote a set of  generators of ${\bf m}$ as $A$-module. Then 
  $$A^{\infty}[R] = A^{\infty}+{\bf m}A^{\infty}, 
  \quad\mbox{and}\quad {\bf m}A^{\infty} = \sum_ix_iA^{\infty}$$
  which gives ${\bf m}A^{\infty}[R] = \sum_ix_iA^{\infty}$.
  Therefore  we can write   $u= \sum_ia_ix_i$, where 
  $a_i\in A^{\infty}$.
  
A map $g\in G$ can be extended to $g:{\bar L}\longto {\bar L}$, where ${\bar L}$ is a fixed algebraic closure of ${\tilde L}$.  Further multiplication by 
any such $g$  induces an identity homomorphism 
  $g:A^{\infty}\longto A^{\infty}$. Therefore
  $u = g(u) = \sum_ia_ig(x_i)$ for all $g\in G$.
  Now
  $$u^d  = \prod_{g\in G} g(u) = \sum_{\nu}a_{\nu}
  x_{\nu},
  \quad\mbox{where}\quad 
  a_{\nu} = a_1^{\nu_1}\cdots a_h^{\nu_h},\quad
  \nu_i\in \N_{\geq 0}
  \quad\mbox{and}\quad \sum_i\nu_i=d$$
  and 
  $$x_{\nu} = \sum_{\beta_1, \ldots, \beta_h}
 \big(g_{\beta_1(1)}(x_1), \cdots, g_{\beta_1(\nu_1)}(x_1)\big) 
 \cdots  \big(g_{\beta_h(1)}(x_h), \cdots, g_{\beta_h(\nu_h)}(x_h)\big),$$
 
 where $$\{\beta_1(1), \ldots, \beta_1(\nu_1), \ldots
 \beta_h(1), \ldots, \beta_h(\nu_h)\} = 
 \{1, 2, \ldots, d\}.$$

 We note that $x_{\nu}\in {\bf m} R_{\tilde L} $ as each $g(x_i)\in R_{\tilde L}$ is integral over $A$. Further  
  $x_{\nu}$ is invariant under the $G$ action, therefore   is in ${\bf m} R_{\tilde L}\cap  A$.
  On the other hand
${\bf m} R_{\tilde L} \cap A = {\bf n}$  because 
  $A\longto R$ and $R\longto 
R_{\tilde L}$
 are integral extensions.
 This gives $\mbox{order}(x_{\nu})\geq 1$ and
 therefore $\mbox{order}(u) = \mbox{order}(u^d)/d \geq 1/d\geq 1/n!$.
 \end{proof}

\section{Test elements}

Now to establish the existence of a test element we first  show  that given an element 
$w$ of $R$ there is an element $w'\in A$ which is an $R$ multiple of $w$ such that 
if $w$ is homogeneous then $w'$ is homogeneous with $\deg w' = n\cdot\deg w$. 

This control over the degree of $w'$ and the test  exponent will give a lower bound  on the asymptotic growth of the $(I+zR)^{[q]}/I^{[q]}$  whenever $z$ is not in  the tight closure of $I$.

In the next  lemma (known in the literature) we show that $N(w)$ is such an element, where
$N(w) = \det~\phi_w$, where $\phi_w$ is the linear transformation $\phi_w:K(R)\longto K(R)$ given by  multiplication by the element $w$.

\vspace{5pt}

\begin{lemma}\label{l2} Let $A\longto R$ be as 
in Notations~\ref{n1} and let
$N:R\tensor_AL\longto L$ be   the norm map. 
Then for a nonzero element $w\in R$  there is a
nonzero element $r\in R$ such that $N(w) = wr$.

Further  if $w$ is  
 a homogeneous element in $R$ then  $N(w)$ is a homogeneous element in $A$ with 
$\deg N(w) = n\cdot \deg w$.
\end{lemma}
\begin{proof}
If $w\in R$ then 
$$\prod_i(X-\sigma_i(w)) =  X^n+a_1X^{n-1}+a_2X^{n-2}+\cdots + a_n \in  L[X].$$

Further  $w$ integral over $A$ implies each $\sigma_i(w)$ is integral over $A$. Therefore
each $a_i\in {\bar L}\cap L$ is integral over $A$ and hence is in $A$.
Therefore 
$$N(w) = a_n = w(-w^{n-1}-a_1w^{n-2}-\cdots-a_{n-1})\in wR,$$
where $w^{n-1}+a_1w^{n-2}+\cdots+a_{n-1}$ is nonzero  as $a_n = \prod_i \sigma_i(w)$ is nonzero.

Now suppose $w$ is a homogeneous element of $R$.

Let $S$ and $T$ denote the set of positive degree homogeneous elements of $A$ and
$R$ respectively.
Let $(S^{-1}A)_0$ be the degree $0$ homogeneous elements of $S^{-1}A$, similarly we define
$(T^{-1}R)_0$. We fix an element $s_0 \in S$ of degree $1$. Then  we have the following.

\vspace{5pt}

\noindent{\bf Claim}.\quad $S^{-1}R = T^{-1}R$.

\vspace{5pt}

\noindent{Proof of the claim}:\quad Note that 
$(S^{-1}A)_0 \longto (S^{-1}R)_0$ is an integral extension as the extension $A\longto R$ is. Therefore $(S^{-1}R)_0$ is a field. 
Further we have $(S^{-1}R)_0 = (T^{-1}R)_0$: because 
for $r/t\in (T^{-1}R)_0$ where $r\in R$ and $t\in T$ are elements of same degree, say $m$. Now $t/s_0^m$ and therefore  
$s_0^m/t \in (S^{-1}R)_0$, which
 gives $r/t = (r/s_0^m)(s_0^m/t)\in (S^{-1}R)_0$. 
In particular it proves the claim as we have 
$$T^{-1}R = (T^{-1}R)_0[X, X^{-1}] =
(S^{-1}R)_0[X, X^{-1}] = S^{-1}R.$$

Consider the diagram of canonical maps
$$\begin{array}{ccccc}
A & \longto & S^{-1}A = (S^{-1}A)_0[X, X^{-1}]&  \longto & S^{-1}A\tensor_AL\\
\downarrow & & \downarrow & & \downarrow\\
R & \longto & S^{-1}R = T^{-1}R = (S^{-1}R)_0[X, X^{-1}] &  \longto & S^{-1}R\tensor_AL.
\end{array}$$

Now any basis  
$\{r_i/s_i\}_{i}$ of $(S^{-1}A)_0$- vector space  $(S^{-1}R)_0$ is a basis of the free $S^{-1}A$-module  $S^{-1}R$. 
Since $S^{-1}R\tensor_AL = K(R)$ and 
$S^{-1}A\tensor_AL = L$ 
it is also a basis of
$K(R)$ as $L$-vector space.

We can also write 
$N(w) = \det(\phi_w)$, where $\phi_w:K(R) \longto K(R)$ 
is the linear transformation of the $L$-vector space $K(R)$ given by 
multiplication by the 
element $w$.
Let $\deg w= n_0$.
Then 
$$\phi_w(\frac{r_i}{s_i}) =
\bigl(\frac{r_i}{s_i}\cdot\frac{w}{{s_0}^{n_0}}\bigr){s_0^{n_0}} = \left(\sum_{j=1}^n\lambda_{ij}\frac{r_j}{s_j}\right)
{s_0^{n_0}} = \sum_{j=1}^n(\lambda_{ij}
{s_0^{n_0}})\frac{r_j}{s_j},$$
where $\lambda_{ij}\in (S^{-1}A)_0$.

In particular $N(w)$ is a homogeneous element with 
$\deg~N(w) = n\deg ({s_0^{n_0}}) = n\cdot \deg w$.
\end{proof}

 Having set up the prerequisite in the graded setup, we are ready  to  refine the statement given in Theorem~6.9 in [HH] as follows.

\begin{propose}\label{p1} The element $c$ given  as  in Notation~\ref{n1}
 is a test element  for every  graded ideal of $R$. 

Further if $I$ is a graded ideal and $z$ is a homogeneous element of $R$ which is not in the tight closure of $I$ then there exists $q_0$   such that
$$(I^{[q]}:_Rz^q) \subseteq {\bf m}^{\lfloor q/q_0(n+1)!\rfloor},\quad\mbox{for all}\quad q \geq q_0.$$
where we can choose any $q_0$ such that $cz^{q_0}\not\in I^{[q_0]}$.\end{propose}
\begin{proof} If $cz^q \in I^{[q]}$ for all $q$ then by definition $z\in I^{\ast}$.

Suppose there is $q_0$ such that 
$cz^{q_0}\not\in I^{[q_0]}$. Then 
$(I^{[q_0]}:_Rcz^{q_0})\subseteq {\bf m}$.

Fix a $q=p^n > 1$.
Let $J_q$ denote the graded ideal $(I^{[qq_0]}:_Rz^{qq_0})$  in $R$. It is enough to prove that if $w\in J_q$ is a homogeneous element then 
$\deg w\geq  q/n(n!)$.

Now for a   nonzero homogeneous element $w\in J_{q}$
the norm function $N:R\longto A$ gives  $N(w) = rw$, where $r\in R$ and $\deg N(w) = n\deg w$.

But then $N(w) z^{q_0q} = (rw)z^{q_0q}\in I^{[q_0q]}$ which gives   
 $$N(w)^{1/q} \in 
(I^{[q_0]}R^{\infty} :_{A^{\infty}} z^{q_0})
\subseteq
(I^{[q_0]}cR^{\infty}:_{A^{\infty}}cz^{q_0})  \subseteq (I^{[q_0]}A^{\infty}[R]:_{A^{\infty}} cz^{q_0}),$$
where the last equality follows from Lemma~\ref{l1}.
On the other hand 
$$(I^{[q_0]}A^{\infty}[R]:_{A^{\infty}} cz^{q_0})\subseteq (I^{[q_0]}A^{\infty}[R]:_{A^{\infty}[R]} c z^{q_0})
= (I^{[q_0]}:_Rcz^{q_0})A^{\infty}[R]  
\subset {\bf m}A^{\infty}[R],$$
where the above equality holds 
because the flatness of $A^{\infty}$ over $A$    implies flatness of 
$A^{\infty}[R] = A^{\infty}\tensor_AR$ over $R$.

Now by Lemma~\ref{l2.5} 
 $N(w)^{1/q}\in {\bf  m}A^{\infty}[R]\cap A^{\infty}$ implies 
$\deg~N(w)^{1/q} \geq 1/n!$. But then 
$\deg w \geq q/n(n!)$. \end{proof}

\vspace{10pt}

\noindent{{\em Proof of Lemma}~\ref{l3}.\quad 
Let $J = I+zR$. 
Consider the canonical  graded 
isomorphic map 
\begin{equation}\label{test}\frac{R}{(I^{[q]}:z^q)}(-m_0q) \longto 
\frac{J^{[q]}}{I^{[q]}}.\end{equation}
Hence 
$$\ell\left({J^{[q]}}/{I^{[q]}}\right)_m = 
\ell\left({R}/{(I^{[q]}:z^q)}\right)_{m-m_0q} 
,\quad\mbox{for all}~~
 m, q.$$

\noindent{Assertion~(1)}.\quad  If $z\in I^*$ then $c\in ( I^{ [q] }:z^q )$ for all $q$, where $\dim(R/cR) = d-1$. Therefore by  (\ref{test}) for every  $m$ 
$$\ell(J^{[q]}/I^{[q]})_{m} \leq \ell(R/cR)_{m-m_0q} =  
O(m-m_0q)^{d-2}.$$
Therefore there is a constant $C>0$ such that for all $m\geq 0$ we have $\ell(J^{[q]}/I^{[q]})_m\leq Cm^{d-2}$ for all $m$.  
Hence the assertion follows by multiplying both the sides by $1/q^{d-1}$ and taking the limit.

\vspace{5pt}

\noindent{Assertion~(2)}.\quad  If $z\not\in I^*$
Then, there is $q_0$ such that
$cz^{q_0}\not\in I^{[q_0]}$ and therefore
$(I^{[q]}:z^q)\subseteq {\bf m}^{\lfloor q\epsilon\rfloor}$, for all $q$, where we take 
$\epsilon = 1/q_0n(n!)$. Hence 
$$\ell\left({J^{[q]}}/{I^{[q]}}\right)_m = 
\ell\left({R}/{(I^{[q]}:z^q)}\right)_{m-m_0q}\geq 
\ell\left({R}/{({\bf m}^{\lfloor q\epsilon\rfloor}}\right)_{m-m_0q} 
,\quad\mbox{for all}~~
 m, q.$$
 Let ${\tilde m}$ be the postulation
 number of the Hilbert polynomial for $(R, {\bf m})$ then for $m$ such that 
${\tilde m}+m_0q < m < m_0q + q\epsilon $ we have

$$\ell\left({{J}^{[q]}}/{I^{[q]}}\right)_m 
\geq \ell(R_{m-m_0q}) = 
\frac{e(R)}{(d-1)!}(m-m_0q)^{d-1}+ O(m-m_0q)^{d-2}.$$
This proves the assertion~(2).
\hspace{250pt} $\Box$

\begin{thm}\label{t1}Let $R$ be  a standard  domain over a perfect field. Let $I$ be a homogeneous ideal of finite colength.  Let $z$ be a homogeneous element such that $z\not\in I^{\ast}_{m_0}$ then
there is $\epsilon >0$ such that 
\begin{enumerate}
\item $f_{R, I}(x) > f_{R, I+zR}(x)$ for all $x\in (m_0, m_0+\epsilon)$
and
\item $f_{R, I}(x) =  f_{R, I+zR}(x)$ for all $x\leq  m_0$.
\end{enumerate}
Equivalently, if $J$ is a homogeneous ideal containing $I$ and  $n_1\in \N$
then 
$$f_{R, I}(x) = f_{R, J}(x) \quad\mbox{for all}\quad x\leq n_1 \iff
J_m \subseteq (I^*)_m\quad\mbox{for all}~~~ m\leq n_1.$$
 \end{thm}
\begin{proof}Let $m_0$ be the integer as in the lemma.
We only need to prove the assertion~(2).

Let $J= I+zR$.
Let $\{f_1, \ldots, f_s\}$ be a  set of homogeneous generators 
of $J$ such that $f_1, \ldots, f_{s_1-1}$ are of degrees
$<m_0$ and $f_{s_1}, \ldots, f_s$ are of degrees $\geq m_0$. Then $s\geq s_1\geq 1$.

We fix $x\in [0, m_0)$.
Then for every $q$, $\lfloor xq \rfloor < m_0q$.
Let  $z_1\in  J^{[q]}$ 
be a homogeneous element of degree $\lfloor xq \rfloor$, then $z_1
= \sum r_if_i^q$, where $r_i$ are homogeneous element 
of degree
$= \lfloor xq \rfloor- q\deg(f_i)$.
This implies $r_{s_1} = \cdots = r_s = 0$ and therefore 
$J^{[q]}_{\lfloor xq \rfloor} = I^{[q]}_{\lfloor xq \rfloor}$, for all $q$.
Hence $f_{R, I}(x) = f_{R, J}(x)$ for  $x < m_0$, further equality holds at $x= m_0$ due to the  
continuity property of the density functions.
\end{proof}

\begin{cor}\label{cor1}Let $I\subseteq J$ be graded 
ideals in $R$ such that $\ell(J^{\ast}/I^{\ast})<\infty$, where $R$ is as in the above lemma. 
Then 
\begin{enumerate}\item
$$m_{I,J}:= \sup\{x\geq 0\mid \liminf_{q\to \infty}
\frac{\ell(J^{[q]}/I^{[q]})_{\lfloor xq\rfloor }}{q^{d-1}} \neq 0\}< \infty.$$ 
\item $$J_{m}\not\subseteq I^*_{m} \implies 
m < m_{I,J} \quad \mbox{and therefore}\quad \bigoplus_{m\geq m_{I,J}} J_m\subseteq I^*.$$
\end{enumerate}
In particular, if $I$ is  a graded ideal of finite colength and
$\alpha(R,I) = \sup\{x\geq 0\mid f_{R,I}(x) >0\}$  the maximum support point of $f_{R,I}$ then 
 $$\bigoplus_{m\geq \alpha(R, I)} {\bf m}_m\subseteq I^*.$$\end{cor}

\begin{proof}Assertion~(1).\quad  By the proof of Lemma~\ref{l3}~(1) it follows that 
$$\liminf_{q\to \infty}\frac{\ell({J^{\ast}}^{[q]}/{I^{\ast}}^{[q]})_{\lfloor xq\rfloor }}{q^{d-1}} 
= \liminf_{q\to \infty}\frac{\ell(J^{[q]}/I^{[q]})_{\lfloor xq\rfloor }}{q^{d-1}}. $$
In particular 
$m_{I^{\ast}, J^{\ast}} = m_{I, J}$.
Let  $\mu = \ell(R_1)$ and $m_0$ be an integer such that 
$(J^{\ast})_m = (I^{\ast})_m$ for all $m\geq m_0$ and 
${\tilde d}$ be the max degree of a set of homogeneous generators of $J^{\ast}$. Then it is  easy to check  that 
$({J^{\ast}}^{[q]})_m = ({I^{\ast}}^{[q]})_m$ for all $m\geq (\mu+m_0+{\tilde d})q$. This implies 
$m_{I^{\ast}, J^{\ast}} < \mu+ m_0+{\tilde d}$.

\vspace{5pt}

\noindent{Assertion~(2)}.\quad Let $z\in J_m\setminus I^*_m$ then by Lemma~\ref{l3}
there is $\epsilon > 0$ such that for all $x\in (m, m+\epsilon)$
$$\liminf_{q\to \infty}
\frac{\ell(J^{[q]}/I^{[q]})_{\lfloor xq\rfloor }}{q^{d-1}} 
 \geq \liminf_{q\to \infty}
\frac{\ell((I+zR)^{[q]}/I^{[q]})_{\lfloor xq\rfloor }}{q^{d-1}} 
 > 0.$$ 
 But then   $m < m_{I, J}$. 
  
The last assertion  follows because for an ideal $I$  of finite colength 
$$\liminf_{q\to \infty}
\frac{\ell({\bf m}^{[q]}/I^{[q]})_{\lfloor xq\rfloor}}{q^{d-1}} = f_{R, I}(x)-f_{R, {\bf m}}(x)$$
and therefore
  $\alpha(R,I) \geq m_{I,{\bf m}}$.
\end{proof}

From the above corollary  we recover 
 the following Proposition~3.1 from  [S] (for another proof see Proposition~2.4 from [B]).

\begin{cor}\label{cor2}If $I$ is a graded ideal of finite colength
 generated by homogeneous elements of degrees
 $m_1\geq m_2\geq \cdots \geq m_n$ then 
 $\oplus_{m\geq m_1+\cdots +m_d} R_m \subseteq I^*$.
\end{cor}
\begin{proof}
Let ${\tilde I}$ be generated by such system of parameters then $\alpha(R, I)\leq \alpha(R, {\tilde I}) = m_1+m_2+\cdots+m_d$.
\end{proof}

\begin{rmks}\label{3.8}\begin{enumerate}
\item 
Note that for graded ideals $I\subseteq J$ of finite colengths, one may have  $m_{I,J}  << \alpha(R,I)$. For  instance in Example~\ref{nondiscrete},  given an integer $n\geq 2$ we have a standard graded ring $(R, {\bf m})$ of dimension $n+1$ and  a family of graded ideals $\{I_{(m)}\}_{m\geq m_1}$ such that 
$$m_{I(m), {\bf m}} = \tfrac{3}{2}+\tfrac{g-1}{p^{m+m_0}d} < 2,\quad\mbox{and}\quad
\alpha(R, I(m)) = c^{I(m)}({\bf m}) = n.$$
In particular 
$$\oplus_{l\geq 2} {\bf m}_l \subseteq I(m)\quad \mbox{and}\quad {\bf m}_1 \not\subseteq  I(m)^*.$$

\item In theorem~\ref{t1}  we have shown that for any ideal $I\subseteq J$ the number
$ \min\{x\mid f_{R, I}(x)-f_{R, J}(x)>0\}$ is always an integer. However the aforementioned 
example shows that 
$m_{I, J} = \max\{x\mid f_{R, I}(x)-f_{R, J}(x)>0\}$ need not be an integer, in fact 
the set  
$\{m_{I(m), {\bf m}}\}_{m}$ is a non discrete set.
\end{enumerate}

\end{rmks}

\section{Some more properties of HK density functions}
\subsection{Symmetry}

Let $R$ be a two dimensional $\N$-graded domain, let 
$I= (x_1,x_2)$ and $J= (x_1,x_2,x_3)$ where 
$x_1,x_2,x_3$ are degree one elements and $(x_1, x_2)$ is an ideal of finite colength. For definitions and relevant properties of vector bundles on nonsingular curves we refer to [TW1].
Also for the notion of HK density functions for normal $\N$ graded domain we refer to [TW2].
\vspace{5pt}

\noindent{\bf Claim}.\quad $f_{R,I}(x)-f_{R,J}(x)$ is a symmetric function supported on the 
interval $[1, 2]$ and the point of symmetry is at  $x= 3/2$.

\vspace{5pt}

\noindent{\underline{Proof of the claim}}:\quad
Let $R\longrightarrow S$ be the normalization of $R$ in $Q(R)$. 
We know $f_{R, I} = f_{S, IS}$ and $f_{R, J} = f_{S, JS}$.
Without loss of generality we assume $IS \neq JS$, {\it i.e.}, $x_3\nin IS$.

Let $X = \mbox{Proj}~S$ be  a nonsingular projective curve. By Demazure 
 $S= \oplus_{n\geq 0}H^0(X, \sO_X(nD)T^i$, where each $\sO_n:= \sO_X(nD)$ is a
Cartier  divisor and
$\sO_n\tensor_{\sO_X}\sO_m\longto \sO_{n+m}$ is an isomorphism.

We consider the following commutative diagram:
$$\begin{array}{ccccccccc}
& & 0 &  &  0 & & 0 &&\\
& & \downarrow &  &  \downarrow & & \downarrow&&\\

0 & \longrightarrow & V & \longrightarrow & \sO\oplus \sO & \longby{\phi} & 
\sO_1 & \longrightarrow & 0\\  
& & \downarrow &  &  \downarrow & & \downarrow&&\\

0 & \longrightarrow & V'& \longrightarrow & \sO\oplus \sO \oplus \sO & \longby{\phi_1} &
\sO_1 & \longrightarrow & 0\\
& &  &  &  \downarrow & & \downarrow&&\\

& &  &  &  \sO& & 0 &&
\end{array}$$

where $\phi$ is given by multiplication by $x, y$
and $\phi_1$ is given by multiplication by $x$, $y$ and $z$.

We recall 
$$f_{R, I}(x) = f_{V, \sO_1}(x)- f_{\oplus^2\sO, \sO_1}(x)~~\mbox{for}~~
x\geq 1.$$

Now $V$ is a line bundle and $\deg~V = -\deg \sO_1 = -d$,
Hence 
$$\begin{array}{ccll}
f_{V, \sO_1} (x) & = & d(2-x) &\quad \mbox{for}\quad 1\leq x\leq 2\\
& = & 0 & ~~\mbox{for}~~x\geq 2
\end{array}$$
$$\begin{array}{ccll}
f_{\oplus^2\sO, \sO_1} (x) & = & 2d(1-x) & \quad \mbox{for}\quad 0\leq x\leq 1\\
& = & 0 & ~~\mbox{for}~~x\geq 1
\end{array}$$
Similarly
$$f_{R, J}(x) = f_{V', \sO_1}(x)- f_{\oplus^3\sO, \sO_1}(x)~~\mbox{for}~~
x\geq 1$$
where
$$\begin{array}{ccll}
f_{\oplus^3\sO, \sO_1} (x) & = & 3d(1-x) & \quad \mbox{for}\quad 0\leq x\leq 1\\
& = & 0 & ~~\mbox{for}~~x\geq 1
\end{array}$$

On the other hand 
 $V'$ is a rank 
$2$ vector bundle of $\deg = -d$.

\begin{enumerate}\item If $V'$ is strongly semistable then 
$$\begin{array}{ccll}
f_{V', \sO_1} & = & d(3-2x) & \quad \mbox{for}\quad 1\leq x\leq 3/2\\
& = & 0 & \quad \mbox{for}\quad 3/2\leq x.
\end{array}$$

\item If $V'$ is not strongly semistable. Then there is $s\geq 0$ such that 
$0\subset \sL\subset F^{s*}V'$ is the HN filtration of $F^{s*}V$.
Since $\mu(\sL) > \mu(F^{s*}V')$, there is $i\in \N$ such that
$$\deg~\sL = \mu(\sL)= -p^sd/2 + i/2\quad\mbox{and}\quad \deg~F^{s*}V'/\sL = 
-p^sd/2 - i/2.$$
Hence the strong HN data of $V'$ is 
$$(\{a_1(V') = -\tfrac{d}{2} + \tfrac{i}{2p^s},   
a_2(V') = -\tfrac{d}{2} - \tfrac{i}{2p^s}\}, \{1, 1\}).$$
This gives
$$\begin{array}{ccll}
f_{V', \sO_1} & = & d(3-2x) &\quad \mbox{for}\quad 1\leq x\leq \frac{3}{2}-
\frac{i}{2dp^s}\\
& = & d(\frac{3}{2}+\frac{i}{2dp^s} -x)&\quad \mbox{for}\quad \frac{3}{2}-
\frac{i}{2dp^s}  \leq x\leq 3/2 + \frac{i}{2dp^s}.\end{array}$$

Here note that, 
since $\alpha(R,I) \geq \alpha(R,J)$, we have 
${3}/{2}+  \frac{i}{2dp^s} \leq 2$.
\end{enumerate}

The above description implies that 
 $$f_{R, I}(x)-f_{R, J}(x) = f_{V, \sO_1}(x)-f_{V', \sO_1}(x)\quad\mbox{for all}\quad x\geq 1.$$ 
This gives

\begin{enumerate}
\item If $V'$ is strongly semistable
then for $x\geq 1$

$$\begin{array}{ccl}
f_{R, I}(x)-f_{R, J}(x) &  = & d(x-1)\quad \mbox{for}\quad 1\leq x\leq 3/2\\
&  = & d(2-x)\quad\mbox{for}\quad 3/2\leq x\leq 2\\
&  = & 0\quad\mbox{for}\quad 2\leq  x.
\end{array}$$

\item If $V'$ is not strongly semistable
then for $x\geq 1$

$$\begin{array}{ccll}
f_{R, I}(x)-f_{R, J}(x) &  = & d(x-1)\quad \mbox{for}\quad 1\leq x\leq \frac{3}{2}-\frac{i}{2dp^s}\\ 
& = & d\left[\frac{1}{2}-\frac{i}{2p^sd}\right]
\quad \mbox{for}\quad \frac{3}{2}-\frac{i}{2dp^s}\leq x \leq \frac{3}{2}+\frac{i}{2dp^s}\\

 & = & d(2-x)  \quad \mbox{for}\quad\frac{3}{2}+\frac{i}{2dp^s}\leq x\leq 2\\
&  = & 0\quad\mbox{for}\quad 2\leq  x
\end{array}$$
\end{enumerate}

\subsection{Difference of HK density functions for parameter ideals}

\begin{thm}\label{sop}Let $I\subseteq J$ be two parameter graded  ideals in a standard graded domain $R$ defined over a perfect field.
 Then $c^I({\bf m}) = c^J({\bf m})$ implies
    $I=J$.
\end{thm}

\begin{proof} Let  
 $I$ and $J$  be generated, respectively by 
$\{f_1, f_2, \ldots, f_d\}$ and $\{g_1, g_2,\ldots, g_d\}$, where each  $f_i$ and $g_j$, respectively, is  
a homogeneous elements of degree $r_i$ and 
$l_j$.  Without loss of generality we can assume that
$$r_1\leq r_2\leq \cdots \leq r_d\quad\mbox{and}  
\quad l_1\leq l_2\leq \cdots \leq l_d.$$ 

On the other hand, by
 Corollary~{3.3} in [TW1], we have 
 $$c^I({\bf m}) = \alpha(R, I) = r_1+\cdots +r_d\quad\mbox{and}\quad 
 c^J({\bf m}) = \alpha(R, J) = l_1+\cdots +l_d.$$
 
 Therefore it is enough to show that if $\sum_ir_i = \sum_il_i$ then $I = J$. We first prove the following.

 \vspace{5pt}
 
\noindent{\bf Claim}.\quad 
 $\{r_1, \ldots, r_d\} = \{l_1, \ldots, l_d\}$.
 
 \vspace{5pt}
 
 \noindent{Proof of the claim}:\quad We are given that  $r_1+\cdots +r_d = l_1+\cdots+l_d$, therefore to prove the claim 
 it is enough to show  $r_i\geq l_i$ for all $i$. 
 It is obvious that $r_1\leq l_1$. Now we 
 choose first  $j$ such that $r_j<l_j$.  Then we have    
$$j\geq 2\quad\mbox{and}\quad r_1\geq l_1, \ldots, r_{j-1}\geq l_{j-1}\quad\mbox{and}\quad r_j <l_j.$$

For  $i\leq j$, if we  write 
 $f_i = \sum_{k}\lambda_kg_k$, where $\lambda_k\in R$
 then  $\lambda_k = 0$ for $k\geq j$, this is because
 $\deg g_k = l_k \geq l_j >r_j \geq r_i = \deg f_i.$

But then 
 $$ I = f_1R+\cdots + f_dR\subseteq  \langle g_1, g_2,  \ldots, g_{j-1}, f_{j+1}, \ldots, f_d\rangle,$$
 where the right hand side is an ${\bf m}$-primary ideal generated by $d-1$ elements.
 This proves the claim.

It is known  that  we have  
 $$e_{HK}(R, I) = e_{HK}(R, J) = e(R)(r_1r_2\cdots r_d),$$ 
which  implies by [HH] that  $I\subseteq J\subseteq I^*$.

Let ${d_1}<{d_2}<\cdots
 < {d_m}$  be  the distinct degrees
 of the above set of generators. Then we can write

$$I = I_{(1)}+I_{(2)}+\cdots +I_{(m)}\quad\mbox{and}\quad 
J = J_{(1)}+J_{(2)}+\cdots +J_{(m)},$$

where $I_{(j)}$ denotes the ideal generated by the degree ${d_j}$ elements of the set $\{f_1, \ldots, f_d\}$. Similarly we define $J_{(j)}$. 
Now we prove the theorem by induction on $m$.

 Now by Proposition~2.1 of [S] the least degree elements of  a graded ideal are precisely  the all least degree elements of its tight closure.
 Therefore 
 $$I_{d_1} \subseteq J_{d_1}\subseteq 
 I^*_{{ d_1}} = I_{d_1}\implies  
 I_{(1)} = J_{(1)}.$$
 
 Now $I/I_{(1)}$ and 
$J/I_{(1)}$ are graded ideals  each generated by s.o.p. of same degrees homogeneous elements in 
  $R/I_{(1)}$. By induction we have 
  $$\mbox{Image of}~\left(I_{(2)}+\cdots + I_{(m)}\right) = \mbox{Image of}~\left(J_{(2)}+\cdots +J_{(m)}\right)\quad\mbox{in}\quad R/I_{(1)},$$
  which gives $I = J$.
 \end{proof}

 \begin{rmk} Following 
example implies that Theorem~\ref{sop} does not hold if the ideals  are not generated by system of parameters.
  \end{rmk}

\vspace{5pt}
\subsection{Some Examples}
\begin{ex}\label{nondiscrete}
 Here we consider a $n+1$ dimensional standard graded ring $R$ with graded maximal ideal ${\bf m}$ and a family $\{I_m\}_{m}$ of graded ideals of finite colengths with the following properties.
 
 There exist integers $g-1, d, m_0, m_1\geq 1$ such that for $m\geq m_1$ we have
   
  \begin{enumerate}
   \item 
  \begin{enumerate}
  \item 
   $c^{I(m)}({\bf m}) = 
  \alpha(R, I(m)) = c^{\bf m}({\bf m}) = \alpha(R, {\bf m}) = n$. 
  \item 
$f_{R, I(m)}(x) - f_{R, {\bf m}}(x) >0 $ for  $x \in 
  (\tfrac{3}{2},\quad \tfrac{3}{2}+\tfrac{g-1}{p^{m+m_0}d})$ and 
  \item   $f_{R, I(m)}(x) - f_{R, {\bf m}}(x) 
=0$ for   all 
 $x\not\in (1, \tfrac{3}{2}+\tfrac{g-1}{p^{m+m_0}d})$.
  \end{enumerate}
  \item
  Further if $m<m'$ then
  \begin{enumerate}
  \item $f_{R, I(m)}(x) -  f_{R, I({m'})}(x)=0$ 
  if $x\not\in (\tfrac{3}{2}-
  \tfrac{g-1}{p^{m+m_0}d},\quad \tfrac{3}{2}+\tfrac{g-1}{p^{m+m_0}d})$, 
   \item $
   f_{R, I(m)}(x) - f_{R, I({m'})}(x) >0$ otherwise.
  \end{enumerate}
\end{enumerate}

We first recall a construction of 
a $2$-dimensional standard graded ring $B$ with a family of graded ideals $\{I_m\}_{m\in \N}$ of finite colengths from  [T2], which was based on a example due to Gieseker [G].
 
 Given an integer $g>1$ and  a prime $p$ there exists a nonsingular curve $X$ of genus $g$ over an algebraically closed field  of characteristic $p$ with a very ample line bundle $\sL$  which is a power
 of the canonical bundle $K_X$ of $X$, and a family of vector bundles $\{E_m\}_{m\in \N}$ satisfying the following.
 
 \begin{enumerate}
  \item $E_m$ is a rank $2$ vector bundle with $\det E_m = \sO_X$.
  \item  $E_m\tensor \sL$ is generated by $3$ global sections with a short exact sequence of $\sO_X$-modules
  \begin{equation}\label{E_m} 0\longto (E_m\tensor \sL)^{\vee}\longto \sO_X\oplus\sO_X\oplus \sO_X
  \longby{\eta} \sL^{\tensor 2}\longto 0.\end{equation}
  
\item There is a line bundle $L_m$ of degree
 $(g-1)/p^{m_0}$
 and a short exact sequence of $\sO_X$-modules
$$0\longto  L_m\longto F^{m*}E_m\longto L_m^{-1}\longto 0$$
\end{enumerate}

giving the strong HN filtration 
$$0\subset L_m\tensor F^{m*}(\sL^{\vee}) \subset 
 F^{m*}(E_m\tensor \sL)^{\vee}$$ of  
$F^{m*}(E_m\tensor \sL)^{\vee}$.
If $d$ denotes the degree of $\sL^{\tensor^{2}}$ then the strong HN data of $(E_m\tensor \sL)^{\vee}$ is 

 $$\Big((a_1(m)=\tfrac{g-1}{p^{m+m_0}}-\tfrac{d}{2},
a_2(m) =  -\tfrac{g-1}{p^{m+m_0}}-\tfrac{d}{2}
), (1,1)\Big).$$

We define  $B= \oplus_{n\geq 0}H^0(X, \sL^{\tensor 2})$ and  $I_m = h_{m1}B+h_{m2}B+h_{m3}B$, where 
the map $\eta$ is given by $(s_1, s_2, s_3)\to 
h_{m1}s_1+h_{m2}s_2+h_{m3}s_3$.
Let ${\bf m}_2$ denote the graded maximal ideal of $B$.

Since we know the strong HN data of the syzygy bundle 
$(E_m\tensor \sL)^{\vee}$ associated to $I_m$, we can compute the HK density functions for $(B, I_m)$ as follows.
 By (\ref{E_m}) for $y\geq  0$ we have
$$f_{B, I_m}(y+1) = f_{\sO_X, (E_m\tensor \sL)^{\vee}}(y+1)-  f_{\sO_X, \oplus \sO_X}(y+1)
=   f_{\sO_X, (E_m\tensor \sL)^{\vee}}(y+1).$$
Therefore 

$$\begin{array}{lcl}
     f_{B, I_m}(y+1) & = & d-2yd\quad\mbox{if}\quad 0\leq y < \frac{1}{2} -\tfrac{g-1}{p^{m+m_0}d}\\
     & = & \frac{g-1}{p^{m+m_0}} + \frac{d}{2} -yd\quad\mbox{if}\quad
     \frac{1}{2} -\tfrac{g-1}{p^{m+m_0}d}\leq 
     y \leq
     \frac{1}{2} +\tfrac{g-1}{p^{m+m_0}d}\\
     & = & 0 \quad\mbox{if}\quad 
     \frac{1}{2} + \tfrac{g-1}{p^{m+m_0}d}\leq y.
    \end{array}$$

    This implies that if $m<m'$ then
    $$\begin{array}{lcl}f_{B, I_m}(y+1) - f_{B, I_{m'}}(y+1) & > & 0\quad\mbox{if}\quad  y\in 
    (\tfrac{1}{2} -\tfrac{g-1}{p^{m+m_0}d},\quad 
    \tfrac{1}{2} +\tfrac{g-1}{p^{m+m_0}d})\\
     & = & 0\quad\mbox{ otherwise}.\end{array}$$

On the other hand $f_{B, {\bf m}_2}(x)\leq f_{B, I_m}(x)$ for all $x$ implies 
 
 $$\begin{array}{lcl}
     f_{B, {\bf m}_2}(y+1) & \leq  & 2\deg\sL-2yd >0\quad\mbox{if}\quad 0\leq y < \frac{1}{2}\\
     & = & 0 \quad\mbox{if}\quad \frac{1}{2} \leq y.
    \end{array}$$
Hence
    $$ 1 < c^{{\bf m}_2}({\bf m}_2) = \tfrac{3}{2} < c^{I_m}({\bf m}_2)
    = \tfrac{3}{2}+\tfrac{g-1}{dp^{m+m_0}}.$$
   Also
   $$\begin{array}{lcl}
f_{B, I_m}(x) - f_{B, {\bf m}_2}(x) & = & 0\quad  \mbox{if}\quad  0\leq x\leq 1\\
& > & 0\quad\mbox{if}\quad
x\in (c^{{\bf m}_2}({\bf m}_2), c^{I_m}({\bf m}_2))\\
& = & 0\quad\mbox{if}\quad
x\geq c^{I_m}({\bf m}_2)).
\end{array}$$

\vspace{5pt}

Now  construct a standard graded ring  $(R, {\bf m})$ with a family of ideals $\{I(m)\}_m$ with the properties as stated above

  Let $A = k[x_1, \ldots, x_n]$ be a polynomial ring over $k$ with ${\bf m}_1 = (x_1, \ldots, x_n)$, where $n\geq 2$ and let 
  $ B$ and 
   $\{I_m\}_{m\in \N}$ as described above. Let 
  ${\bf m}_2$ be the
  graded maximal ideal of $B$.
  
We consider the Segre product of $A$ and $B$ as the standard graded ring 
  $$R = A\# B = \oplus_{n\geq 0}A_n\tensor_k B_n,$$
  with graded ideals of finite colengths
  $$I(m) = {\bf m}_1\# I_m = \oplus_{n\geq 0} ({\bf m}_1)_n\tensor (I_m)_n,\quad 
  {\bf m} = {\bf m}_1\# {\bf m}_2 = 
  \oplus_{n\geq 0} ({\bf m}_1)_n\tensor ({\bf m}_2)_n,
  .$$
  
  Now by Theorem~2.17 in [T1] we have
  $$f_{R, {\bf m}}(x) = \frac{x^{n-1}}{(n-1)!}
  f_{B, {\bf m}_2}(x) + (d)(x)f_{A, {\bf m}_1}(x) -
  f_{A, {\bf m}_1}(x)\cdot f_{B, {\bf m}_2}(x)$$
  and 
  $$f_{R,I(m)}(x) = \frac{x^{n-1}}{(n-1)!}
  f_{B, I_m}(x) + (d)(x)f_{A, {\bf m}_1}(x) -
  f_{A, {\bf m}_1}(x)\cdot f_{B, I_m}(x),$$
 where $x^{n-1}/(n-1)!$ and    $(d)x$ denote
 the Hilbert-Samuel density functions of $A$ and $B$ respectively.

 Let $m_1>0$ be an integer such that 
 $ \tfrac{3}{2}+\tfrac{g-1}{p^{m_1+m_0}d}<2$
  then assertion~(1)(a) follows from Lemma{} of [TW1] for   $m \geq m_1$, because 
 we know $c^{{\bf m}_1}({\bf m}_1) = n\geq 2$
 $$\alpha(R, I(m)) =
 c^{I(m)}({\bf m}) = \max\{c^{{\bf m}_1}({\bf m}_1), c^{I_m}({\bf m}_2)\} = \max\{n,  \tfrac{3}{2}+\tfrac{g-1}{dp^{m+m_0}}\} =n$$
 
and
$$ \alpha(R, {\bf m}) =  c^{\bf m}({\bf m}) = \max\{c^{{\bf m}_1}({\bf m}_1), c^{{\bf m}_2}({\bf m}_2)\} = n.$$

Note that 
  $$f_{R, I(m)}(x)-f_{R, {\bf m}}(x) = 
 \left( \frac{x^{n-1}}{(n-1)!} - 
 f_{A, {\bf m}_1}(x)\right)
 \left(f_{B, I_m}(x)-
 f_{B, {\bf m}_2}(x)\right)$$ 
  and for $m< m'$
  $$f_{R, I(m)}(x)-f_{R, I(m')}(x) = 
 \left( \frac{x^{n-1}}{(n-1)!} - 
 f_{A, {\bf m}_1}(x)\right)
 \left(f_{B, I_m}(x)-
 f_{B, I(m')}(x)\right)$$ 

By Example~3.1 in [T1] that 
  $${x^{n-1}}/{(n-1)!} - 
 f_{A, {\bf m}_1}(x) > 0\quad\mbox{for all}\quad x> 1.$$

Hence it is enough to prove the assertions (1)~(b) and 
(1)~(c) follows as we have proved above that 
$f_{B, I_m}(x) - f_{B, {\bf m}_2}(x) = 0 $ outside the interval $(1, c^{Im}({\bf m}_2)$ and $>0$ on the interval $(\tfrac{3}{2}, \quad 
c^{I_m}({\bf m}_2)$.

 Similarly the assertions~(2)(a) and (2)(b) because the  same holds for 
$f_{B, I_m}(x)-
 f_{B, I_{m'}}(x)$.

 \end{ex}

 \end{document}